\documentclass[11pt,letterpaper]{amsart}
\usepackage[left=.98in,right=.98in,top=.81in,bottom=.83in,footskip=.37in]{geometry}
\usepackage[T1]{fontenc}
\usepackage{lmodern,microtype,amsmath,amssymb,amsthm,mathtools}
\usepackage[hidelinks]{hyperref}
\hypersetup{pdftitle={Inhomogeneous bounded orbits of diagonal groups}}
\newcommand{\R}{\mathbb R}
\newcommand{\Z}{\mathbb Z}
\newcommand{\Q}{\mathbb Q}

\DeclareMathOperator{\SL}{SL}
\DeclareMathOperator{\Sp}{Sp}
\DeclareMathOperator{\diag}{diag}
\DeclareMathOperator{\Ad}{Ad}

\DeclareMathOperator{\Lie}{Lie}
\newtheorem{theorem}{Theorem}

\newtheorem{corollary}[theorem]{Corollary}
\newtheorem{prop}{Proposition}[section]
\newtheorem{lem}[prop]{Lemma}
\newtheorem{conjecture}{Conjecture}
\newtheorem{question}[conjecture]{Question}
\theoremstyle{definition}
\newtheorem{definition}{Definition}[section]
\newtheorem*{definition*}{Definition}
\theoremstyle{remark}
\newtheorem*{remark}{Remark}
\title{Inhomogeneous bounded orbits of diagonal groups}
\date{\today}
\author{Zhijing Wendy Wang}
\address[Wang]{Department of Mathematics, University of Chicago, Chicago, Illinois 60637, United States of America}
\email{zhijingw@uchicago.edu}

\author{Yuming Wei}
\address[Wei]{Morningside Center of Mathematics, Chinese Academy of Sciences, No.~55, Zhongguancun East Road, Beijing 100190, China}
\email{weiyuming@amss.ac.cn}
\begin{document}

\begin{abstract}
We construct bounded orbits with inhomogeneous closures and no one-parameter factor for the Cartan subgroup in $\Sp_{2m}(\R)/\Sp_{2m}(\Z),\; m\ge 2$ and for diagonal subgroups of every rank from $2$ to $n-2$ in $\SL_n(\R)/\SL_n(\Z),\; n\ge4$. 
\end{abstract}

\maketitle

\section{Introduction}
 Let $G$ be a connected (simple) Lie group and $\Gamma<G$ a lattice. A basic question in homogeneous dynamics is to describe subgroup orbits in $G/\Gamma$. Margulis~\cite{Margulis87} proved the Oppenheim conjecture using rigidity of $\operatorname{SO}(2,1)$-orbits in $\SL_3(\R)/\SL_3(\Z)$. Ratner~\cite{Rat} later showed that if $H\le G$ is generated by one-parameter unipotent subgroups, then for every $x\in G/\Gamma$ the orbit closure $\overline{Hx}$ is homogeneous, i.e., $\overline{Hx}=Fx$ for some closed subgroup $F\le G$.

For diagonal subgroups much less is known. In a simple Lie group $G$, a \emph{diagonal subgroup} is a closed connected subgroup $T\le G$ whose adjoint action is simultaneously diagonalizable over $\R$. Its \emph{rank} is $\mathrm{rank }\; T=\dim T$. A \emph{Cartan subgroup} (also called the full diagonal group) of $G$ is a maximal diagonal subgroup, which is unique up to conjugacy. For example, let $G=\SL_n(\R),\ \Gamma=\SL_n(\Z)$. Then the group of positive diagonal matrices $A_n$ is a Cartan subgroup of rank $n-1$. 

In 1955, Cassels and Swinnerton-Dyer ask the following (stated as ~\cite[Hypothesis A]{CSD}, which they believed to be false) and showed a negative answer implies Littlewood's conjecture.
\begin{question}~\label{conj:CSD}
    Does there exists three linear forms $\ell_1,\ell_2,\ell_3$ of $3$-variables that satisfy $$\inf_{0\neq x\in\Z^3} |\ell_1(x)\ell_2(x)\ell_3(x)|>0,$$ and the polynomial $\ell_1 \ell_2\ell_3$ is not proportional to an integer coefficient polynomial?
\end{question}

A negative answer is equivalent to the famous Margulis's conjecture for $n=3$.

\begin{conjecture}[Margulis~\cite{Margulis}]\label{conj:fullmarg}
For $n\ge3$ and $x\in\SL_n(\R)/\SL_n(\Z)$, if $A_n x$ is bounded, then $x$ is periodic, i.e. its stabilizer $\mathrm{Stab}_{A_n}(x)$ is a lattice in $A_n$.
\end{conjecture} 

Another reason to expect rigidity for higher-rank diagonal actions comes from a theorem of Furstenberg~\cite[Theorem~IV.1]{Furstenberg}: every orbit under multiplication by $2$ and $3$ on $\R/\Z$ is either finite or dense, despite the fact that each multiplication has many complicated infinite non-dense orbits. 

We say an orbit closure $\overline{Tx}$ is \emph{homogeneous} if $\overline{Tx}=Fx$ for a closed subgroup $F\le G$. Conjecture~\ref{conj:fullmarg} implies that the closure of any bounded $A_n$-orbit is homogeneous. 

There have been many efforts and partial results towards an affirmative proof of Conjecture~\ref{conj:fullmarg}. Lindenstrauss and Weiss~\cite[Theorem~1.3]{LW} showed that every $A_n$-orbit closure containing a compact $A_n$-orbit is homogeneous. Einsiedler, Katok and Lindenstrauss~\cite[Theorem~10.2]{EKL} showed that the points with bounded $A_n$-orbits form a set of Hausdorff dimension $n-1$. An and Weiss~\cite[Theorem~2]{AW} showed that Conjecture~\ref{conj:fullmarg} is equivalent to every compact $A_n$-minimal set being a single orbit. 

In this paper, we give some negative evidence, disproving the analogue of Conjecture~\ref{conj:fullmarg} in $\Sp_{2m}(\R)/\Sp_{2m}(\Z)$ and establishing the following stronger form of inhomogeneity of higher-rank diagonal orbits.
\begin{definition}
Let $T\le G$ be a diagonal subgroup. For $x\in G/\Gamma$, we say that the orbit $Tx$ is \emph{countably inhomogeneous} if, for any countable family of proper closed subgroups $F_j<G$ and basepoints $x_j\in G/\Gamma$ with closed orbits $F_jx_j$,
\begin{equation}\label{eq:noncover}
 \overline{Tx}\setminus Tx
 \ \nsubseteq\ \bigcup_{j=1}^{\infty}F_jx_j.
\end{equation}

We say that $Tx$ is \emph{countably strongly inhomogeneous} if \eqref{eq:noncover} holds for all proper closed $F_j<G$ and $x_j\in G/\Gamma$, even when the orbits $F_jx_j$ need not be closed.
\end{definition}

By definition, countably strongly inhomogeneous implies countably inhomogeneous. If $G$ is simple and $\mathrm{rank}(T)\ge 2$, then both imply that $Tx$ has no one-parameter factor in the sense of Margulis~\cite{Margulis}.

We show that the analogue of Conjecture~\ref{conj:fullmarg} is false for $G=\Sp_{2m}(\R)$.

\begin{theorem}\label{thm:sp}
For $m\ge2$, let $G=\Sp_{2m}(\R)$, $\Gamma=\Sp_{2m}(\Z)$ and $T$ be a Cartan subgroup of $G$. Then there exists $x\in G/\Gamma$ such that $Tx$ is bounded and countably strongly inhomogeneous.
\end{theorem}

\begin{remark}
If we view $\Sp_{2m}(\R)$ as a subgroup of $\SL_{2m}(\R)$ and consider the natural embedding of $Tx$ in $\SL_{2m}(\R)/\SL_{2m}(\Z)$, the same construction as in Theorem~\ref{thm:sp} also gives a bounded and countably strongly inhomogeneous orbit of the rank $m$ diagonal subgroup $T$. 
 
 A similar construction also works in $\SL_{n}(\R)/\SL_{n}(\Z)$ for both even and odd $n$ and gives bounded and countably strongly inhomogeneous orbits of diagonal groups of rank $2\le r\le \lfloor n/2\rfloor$.

 If we consider the full $A_n$-orbit, then the same proof with a slightly different construction gives countably strongly inhomogeneous orbits that are not bounded and whose orbit closures have Haar measure zero.
 \end{remark}

 This implies an affirmative answer to an analogue of Question~\ref{conj:CSD}.

\begin{corollary}\label{cor:forms}
For $m\ge2$, there exist $2m$ linear forms $\ell_1,\ldots,\ell_m, l_1,\ldots, l_m$ in $2m$ variables that satisfy both of the following:
\begin{enumerate}
\item[\textup{(i)}] $\displaystyle\inf_{w\in\Z^{2m}\setminus\{0\}}\max_{1\le i\le m}|\ell_i(w)l_i(w)|>0;$
\item[\textup{(ii)}] $\mathbb R[\ell_1l_1,\ldots,\ell_ml_m]\cap\mathbb Q[w_1,\ldots,w_{2m}]=\mathbb Q.$
\end{enumerate}
\end{corollary}
\begin{proof}
Take $G,\Gamma,x=g\Gamma$ as in Theorem~\ref{thm:sp} with $T=\{\diag(D,D^{-1}):D\in A_m\}$. Take coordinates $(w_1,...,w_{2m})\in \R^{2m}$. For $1\le i\le m$, let
\[
 \ell_i(w)=(gw)_i,\qquad l_i(w)=(gw)_{m+i}.
\]
By Mahler's compactness criterion, the boundedness of $Tx$ implies
\[
 \inf_{0\ne w\in\Z^{2m}}\max_i|\ell_i(w)l_i(w)|
 =\inf_{0\ne w\in\Z^{2m}}\inf_{t\in T}\|tgw\|_\infty^2>0.
\]

Suppose \textup{(ii)} fails, then there exists a nonconstant integral polynomial $f\in\R[\ell_1l_1,\ldots,\ell_ml_m]$ whose stabilizer $H$ in $G$ contains $g^{-1}Tg$ and is proper and closed.
Thus
\[
 \overline{Tx}\subseteq gH\Gamma/\Gamma=(gHg^{-1})x,
\]
contradicting Theorem~\ref{thm:sp}.
\end{proof}

For $G=\SL_n(\R)$, we also find countably inhomogeneous orbits for subgroups $T\le A_n$ of rank $2\le r\le n-2$.

\begin{theorem}\label{thm:sl}
For $n\ge4$, there exist $x\in\SL_n(\R)/\SL_n(\Z)$ and nested closed connected diagonal subgroups $T_2\subseteq\cdots\subseteq T_{n-2}$ of $A_n$, with $\dim T_r=r$, such that each orbit $T_r x$ is bounded and countably inhomogeneous.
\end{theorem}

\begin{remark}
The orbits constructed in Theorem~\ref{thm:sl} are not countably strongly inhomogeneous. In fact, their closures can be covered by three nonclosed orbits of proper closed subgroups.
\end{remark}

\subsection{Prior results}

Rees (see~\cite[\S5]{LW}) constructed an inhomogeneous orbit closure for the full diagonal group on a compact quotient of $\SL_3(\R)$. Her example admits a one-parameter factor.
Margulis~\cite[\S1.1]{Margulis} conjectured that in the absence of such a factor every diagonal orbit closure is homogeneous.

For $n\ge6$, Maucourant~\cite[Theorem~1]{Mauc} gave an unbounded counterexample of rank $n-3$ on $\SL_n(\R)/\SL_n(\Z)$ and one of rank $n-2$ on a compact quotient of $\SL_n(\R)$ (see also \cite[Example~7]{Ben}).

Shapira~\cite[Theorem~6.2]{Sha} gave an unbounded counterexample for the full diagonal group on $\SL_3(\R)/\SL_3(\Z)$.
For this and related orbits $Tx$, Lindenstrauss and Shapira~\cite[Theorem~1.5]{LS} showed $\overline {Tx}\setminus Tx$ is covered by two closed orbits of proper subgroups.

For $\SL_n(\R)/\SL_n(\Z)$ and an arithmetic quotient of $\operatorname{SO}(2,3)$, Tomanov~\cite[Corollary~1.4]{TomH} constructed unbounded orbits of the Cartan group $T$ for which $\overline {Tx}\setminus Tx$ consists of four closed $T$-orbits. 

Over certain function fields of positive characteristic, Huang and Shi~\cite{HS} constructed a bounded nonclosed orbit of the full diagonal group in dimension four.

None of the real examples above is countably inhomogeneous.

Theorems~\ref{thm:sp} and \ref{thm:sl} contradict Margulis's orbit closure conjecture~\cite[\S1.1]{Margulis} and Lindenstrauss's conjecture~\cite[Conjecture~7]{ELsurvey}, which predicts that for a nondense orbit $Tx$ of rank at least two in $G/\Gamma$,  $\overline{Tx}\setminus Tx$ can be covered by finitely many cosets of proper $\Q$-subgroups of $G$. 
Theorem~\ref{thm:sp} also disproves Tomanov's conjecture~\cite[Conjecture~2]{Tom10}, which states that for any nondense full Cartan orbit $Tx$,  $\overline{Tx}\setminus Tx$ can be covered by finitely many closed orbits of proper closed subgroups containing $T$.

Conjecture~\ref{conj:fullmarg} remains open. 

\section*{Acknowledgment}
We thank Yitwah Cheung, Weikun He, Amie Wilkinson, Jinxin Xue, and Pengyu Yang for many useful suggestions. 

\section*{AI Disclosure}
This paper was prepared with the help of generative AI.
The main results of this paper were discovered during guided conversations with generative AI, while the authors were trying to use bounded orbits of the $\diag(e^t,e^t,e^{-2t})$-flow built in~\cite{CWZ} to build more examples of bounded orbits of diagonal groups. 
The authors later simplified the argument and wrote most of the paper by hand. Generative AI was also used for literature research and checking the paper. The authors take full responsibility for the final contents.

\section{The symplectic case}\label{sec:sp}

We view $\Sp_{2m}(\R)$ as the subgroup of $\SL_{2m}(\R)$ preserving the standard $2$-form $\sum_{i=1}^m du_i\wedge dv_i$ in coordinates $(u_1,\ldots,u_m,v_1,\ldots,v_m)\in\R^{2m}$.
The inclusion induces the map
\[
 j:\Sp_{2m}(\R)/\Sp_{2m}(\Z)\longrightarrow \SL_{2m}(\R)/\SL_{2m}(\Z),\qquad
 h\Sp_{2m}(\Z)\longmapsto h\SL_{2m}(\Z).
\]

We identify points in $\SL_{2m}(\R)/\SL_{2m}(\Z)$ with unimodular lattices in $\R^{2m}$.

Take a Cartan subgroup $T=\{\diag(D,D^{-1}):D\text{ is positive diagonal}\}<\Sp_{2m}(\R)$. We shall construct the base point $x$ related to a lattice $L\in \SL_2(\R)/\SL_2(\Z)$, by taking the product $L^m$ and then mixing the second coordinates by a matrix. 

\subsection{Construction of the lattice and proof of Theorem~\ref{thm:sp}}\label{sec:criteria}
For $M\in\SL_m(\Z)$ and $L\in\SL_2(\R)/\SL_2(\Z)$, consider the lattice
\[
\Lambda_M(L):=\{(u,Mw):(u_i,w_i)\in L,\ 1\le i\le m\}
 \in\SL_{2m}(\R)/\SL_{2m}(\Z).
\]

It can be lifted to define a homomorphism:
\[
 \iota_M:\SL_2(\R)\longrightarrow\SL_{2m}(\R),\qquad
 \begin{pmatrix}a&b\\c&d\end{pmatrix}
 \longmapsto\begin{pmatrix}aI_m&bM^{-1}\\cM&dI_m\end{pmatrix}.
\] The embedding  $\SL_2(\R)/\SL_2(\Z)\hookrightarrow \SL_{2m}(\R)/\SL_{2m}(\Z)$ induced by $\iota_M$ is exactly the map $L\mapsto \Lambda_M(L)$.

Note that $\iota_M(\SL_2(\R))\subseteq\Sp_{2m}(\R)$ if and only if $M$ is symmetric. Therefore, for a symmetric matrix $M\in\SL_m(\Z)$, $\iota_M$ induces an embedding \[\iota_M: \SL_2(\R)/\SL_2(\Z)\hookrightarrow \Sp_{2m}(\R)/\Sp_{2m}(\Z),\quad
 \iota_M(g\Z^2)=\iota_M(g)\Sp_{2m}(\Z),\quad
 j(\iota_M(L))=\Lambda_M(L)
\] which we also denote by $\iota_M$ with a slight abuse of notation.

\begin{definition}
    We say that a matrix $M\in \mathrm{GL}_m(\R)$ is \emph{generic} if all its principal minors are nonzero and $M$ preserves no nonzero proper coordinate subspace $\oplus_{i\in I}\R e_{i},\; \varnothing\subsetneq I\subsetneq \{1,2,\ldots,m\}$.
    
    For $M=\begin{pmatrix}
        a&b\\c&d
    \end{pmatrix}\in \mathrm{GL}_2(\R)$, it is generic if and only if $abcd\neq 0.$
\end{definition}

We shall pick $x=\iota_M(L)$ for an appropriate lattice $L\subset \R^2$. We first show boundedness of $Tx$. For $d_t=\diag(e^{-t},e^t)\in\SL_2(\R)$, we have $\iota_M(d_t)\in T$ and $\iota_M(d_t L)=\iota_M(d_t)\iota_M(L)$.

\begin{lem}\label{lem:bounded}
Let $M\in\SL_m(\Z)$ be symmetric and generic and let $L\in\SL_2(\R)/\SL_2(\Z)$, then the orbit $T\iota_M(L)$ is bounded if
$\{d_tL:t\in\R\}$ is bounded in $\SL_2(\R)/\SL_2(\Z)$.
\end{lem}

To prove non-homogeneity, we observe that for generic $M,g$, the diagonal group $T$ and the matrix $\iota_M(g)$ ``generate'' the whole group $\Sp_{2m}(\R)$. This gives the following criterion.

\begin{lem}\label{lem:sp}
Let $M\in\SL_m(\Z)$ be symmetric and generic.
Suppose $g_1,g_2\in\SL_2(\R)$, such that $g_1g_2^{-1}$ is generic, then for any proper closed subgroup $F<\Sp_{2m}(\R)$ and $f\in \Sp_{2m}(\R)$,
\[
 T\iota_M(g_1)\cup T\iota_M(g_2)\nsubseteq Ff.
\]
\end{lem}

Moreover, using continued fraction descriptions, we construct a bounded $d_t$-orbit in $\SL_2(\R)/\SL_2(\Z)$ with a complicated limit set.

\begin{prop}\label{prop:directions}
There exists $L\in\SL_2(\R)/\SL_2(\Z)$ such that the diagonal orbit $\{d_tL:t\in\R\}$ is bounded; and there exists an uncountable set $\mathcal G\subset \SL_2(\R)$ such that $g\Z^2\in \overline{\{d_tL:t\in\R\}}$ for any $g\in \mathcal G$, and $g_1g_2^{-1}$ is generic for any $g_1\neq g_2\in \mathcal G$.
\end{prop}

The proofs of these results will be postponed to Subsections~\ref{sec:prop-proofs} and~\ref{sec:planar}. With these preparations, we are ready to prove Theorem~\ref{thm:sp}.

\begin{proof}[Proof of Theorem~\ref{thm:sp}]
Take a symmetric generic matrix $M\in\SL_m(\Z)$. Let $x=\iota_M(L)$, where $L\in \SL_2(\R)/\SL_2(\Z)$ is given by Proposition~\ref{prop:directions} with the uncountable family $\mathcal G$. 

By Lemma~\ref{lem:bounded}, the orbit $Tx$ is bounded.

Suppose $\overline{Tx}\subset Tx\cup(\cup_{j=1}^\infty F_jx_j)$, where $F_j<G$ are proper closed subgroups, then for any $g\in \mathcal G$,
\[T\iota_M(g\Z^2)\subseteq\overline{Tx}\subset Tx\cup(\cup_{j=1}^\infty F_jx_j).\]
After lifting to $G$, this gives a cover of $T\iota_M(g)$ by countably many right cosets of $F_j$ or $T$ that are independent of $g$. By Baire's theorem, one such coset $Ff$ contains $W\iota_M(g)$ for some nonempty open subset $W\subseteq T$. This shows that $WW^{-1}\subseteq F$, so $T\subseteq F$ and $T\iota_M(g)\subseteq Ff$. 

Since there are only countably many lifted cosets, there exists a coset that contains at least two distinct members of the uncountable family, contradicting Lemma~\ref{lem:sp}.
\end{proof}

\subsection{Proofs of Lemmas~\ref{lem:bounded} and~\ref{lem:sp}}\label{sec:prop-proofs}

\begin{proof}[Proof of Lemma~\ref{lem:bounded}]
The map $j$ is injective, closed and proper. So we only need to check boundedness in $\SL_{2m}(\R)/\SL_{2m}(\Z)$.

By Mahler's criterion, if $\{d_tL:t\in\R\}$ is bounded, then $\kappa(L)=\inf_{0\ne(x,y)\in L}|xy|>0$.

 We claim that there exists a constant $\lambda_M>0$ such that for any nonzero $(u,Mw)\in j(\iota_M(L))$,
 \begin{equation}\label{eq:positive}
 \max_{i: w_i\neq 0}\left|\frac{(Mw)_i}{w_i}\right|
 \ge \lambda_M.
\end{equation}
Indeed, the left-hand side is bounded below by the minimal singular value of the principal submatrix in coordinates $\{i: w_i\neq 0\}$. The set $\{i:w_i\ne0\}$ is nonempty since $\kappa(L)>0$, and there are only finitely many such choices of these sets. This gives a uniform lower bound depending only on $M$.

In other words, for any nonzero $(u,Mw)\in j(\iota_M(L))$, there exists an $i$ for which
\[
             |u_i(Mw)_i|\ge\lambda_M |u_iw_i|\ge\lambda_M\kappa(L)
\] 
By Mahler's criterion and invariance of these product under $T$, this shows that $j(T\iota_M(L))$ is bounded. Combining with properness of $j$, the orbit $T\iota_M(L)$ is also bounded in $\Sp_{2m}(\R)/\Sp_{2m}(\Z)$.
\end{proof}

\begin{proof}[Proof of Lemma~\ref{lem:sp}]
Suppose $
 T\iota_M(g_1)\cup T\iota_M(g_2)\subseteq Ff
$. Then $T\subseteq F$ and
$k=\iota_M(g_1g_2^{-1})\in F$. By the genericity of $g_1g_2^{-1}$, we have
$g_1g_2^{-1}=\left(\begin{smallmatrix}a&b\\c&d\end{smallmatrix}\right)$
where $abcd\ne0$. Let $\mathfrak f=\Lie(F)$ and
$H=\diag(I_m,-I_m)\in\Lie(T)$. Then
\[
 \Ad(k)H=
 \begin{pmatrix}
 (ad+bc)I_m&-2abM^{-1}\\
 2cdM&-(ad+bc)I_m
 \end{pmatrix}\in\mathfrak f.
\]

Let $\varepsilon_i$ denote the weight of $T$ on the $u_i$-axis and $\mathfrak g_\alpha$ the root space corresponding to $\alpha$. The principal minor condition implies that all diagonal entries of $M$ and $M^{-1}$ are nonzero. By $\operatorname{Ad}(T)$-invariance of $\mathfrak f$, the above formula gives
\begin{align*}
\mathfrak g_{\pm2\varepsilon_i}\subseteq\mathfrak f
\quad\text{for all }i,
\qquad
\mathfrak g_{-\varepsilon_i-\varepsilon_j}\subseteq\mathfrak f
\quad\text{if }i\ne j,\ M_{ij}\ne0.
\end{align*}
Taking brackets with $\mathfrak g_{2\varepsilon_i}$ and $\mathfrak g_{2\varepsilon_j}$, respectively, we obtain
\begin{align*}
\mathfrak g_{\pm(\varepsilon_i-\varepsilon_j)}
\subseteq\mathfrak f
\qquad\text{whenever }i\ne j,\ M_{ij}\ne0.
\end{align*}
Let $I\subseteq\{1,\ldots,m\}$ be maximal such that
$\mathfrak g_{\varepsilon_i-\varepsilon_j}\subseteq\mathfrak f$ for all distinct $i,j\in I$.
If $I$ is proper, genericity of $M$ gives $i\in I$ and $j\notin I$ with $M_{ij}\ne0$. Then by the root-space bracket relation, $I\cup\{j\}$ has the same property, so $I$ is not maximal. Therefore, $\mathfrak f$ contains all simple root spaces and their opposites which shows $\mathfrak f=\mathfrak{sp}_{2m}(\mathbb R)$. It follows that $F=\mathrm{Sp}_{2m}(\mathbb R)$ which contradicts with the assumption.
\end{proof}

\subsection{Construction of the planar lattice}\label{sec:planar}

\begin{proof}[Proof of Proposition~\ref{prop:directions}]
Let $C$ be the Cantor set of numbers whose continued fraction
expansions $[0;c_1,c_2,\ldots]$ have all partial quotients in
$\{1,2\}$. The maps $z\mapsto 1/(c+z)$, $c=1,2$, send
$[1/3,3/4]$ into disjoint subintervals and have Lipschitz constants
at most $9/16$. In particular, if $x,y\in C$ agree in their first
$m$ digits, then $|x-y|<(9/16)^m$.

Given a two-sided sequence $(c_j)_{j\in\Z}\in\{1,2\}^{\Z}$, write
\begin{align*}
 x_j=[0;c_j,c_{j+1},\ldots],\qquad
 y_j=[0;c_{j-1},c_{j-2},\ldots].
\end{align*}
Put
\begin{align*}
 B(x,y)=\frac1{\sqrt{1+xy}}
 \begin{pmatrix}1&y\\-x&1\end{pmatrix},
 \qquad L=B(x_0,y_0)\Z^2.
\end{align*}
We first show that the $d_t$-orbit of $L$ is bounded for any
choice of the sequence.

Let $r_j=\tfrac12\log((c_j+y_j)/x_j)$,
$Q_j=\left(\begin{smallmatrix}c_j&1\\1&0\end{smallmatrix}\right)$
and $R=\diag(1,-1)$. It follows from the identities
\begin{align*}
 x_{j+1}=1/x_j-c_j,\qquad y_{j+1}=1/(c_j+y_j)
\end{align*}
that
\begin{align*}
 d_{r_j}B(x_j,y_j)Q_j=RB(x_{j+1},y_{j+1}).
\end{align*}
Define $T_0=0$ and $T_{j+1}=T_j+r_j$ for $j\in\Z$.
As $Q_j\Z^2=\Z^2$ and $R$ commutes with $d_t$, iteration gives
\begin{align*}
 d_{T_j}L=R^jB(x_j,y_j)\Z^2
         =B(x_j,y_j)\Z^2
 \qquad\text{for even }j.
\end{align*}
Moreover,
 $\log(4/3)\le r_j=-\tfrac12\log(x_jy_{j+1})\le\log 3$.
Hence the entire orbit is contained in the compact set
$ \{d_sB(x,y)\Z^2:x,y\in C,\ 0\le s\le 2\log 3\}$.

We now choose the sequence so that the orbit closure contains
$B(x,x)\Z^2$ for every $x\in C$.
Set $c_j=1$ for $j<0$. For the nonnegative indices, concatenate
the blocks $w^{\mathrm{rev}}w$ over all nonempty words $w$ of even
length in $\{1,2\}$, in order of nondecreasing length, where
$w^{\mathrm{rev}}$ denotes the reversal of $w$.
At the midpoint of each block the corresponding index $j$ is even,
and both $x_j$ and $y_j$ begin with $w$.
Fix $x=[0;a_1,a_2,\ldots]\in C$ and let $j_n$ be the midpoint
index of the block corresponding to $w=a_1\cdots a_{2n}$.
Then
\[
 \max\{|x_{j_n}-x|,|y_{j_n}-x|\}<(9/16)^{2n}.
\]
Consequently, $T_{j_n}\to+\infty$ and
\[
 d_{T_{j_n}}L\longrightarrow k_x\Z^2,\qquad
 k_x=B(x,x)=\frac1{\sqrt{1+x^2}}
 \begin{pmatrix}1&x\\-x&1\end{pmatrix}.
\]
The set $\mathcal G=\{k_x:x\in C\}$ is uncountable. For distinct
$x,y\in C$, all entries of
\begin{align*}
 k_xk_y^{-1}
 =\frac1{\sqrt{(1+x^2)(1+y^2)}}
 \begin{pmatrix}1+xy&x-y\\y-x&1+xy\end{pmatrix}
\end{align*}
are nonzero, as required.
\end{proof}

\section{Proof of Theorem~\ref{thm:sl}}\label{sec:sl}

Take the rank $n-2$ diagonal subgroup $T=\{1\}\times A_{n-1}<\SL_n(\R)$. We start with a periodic orbit $T\Lambda$ and mix the first two coordinates of $\Lambda$ to get a bounded inhomogeneous orbit.

Fix a totally real field $K$ of degree $k=n-1$ with embeddings $\sigma_1,\ldots,\sigma_k: K\to \R$. Let $\mathcal O_K$ be its ring of integers and take
\[
 L_K=\{c_K(\sigma_1(\alpha),\ldots,\sigma_k(\alpha)):\alpha\in\mathcal O_K\},
\]
where $c_K>0$ normalizes covolume. By Dirichlet's unit theorem $A_kL_K$ is compact.

We use the coordinates $(u,v_1,\ldots,v_k)\in \R^n=\R\oplus \R^{n-1}$. 

Let $\Lambda=\Z \oplus L_K$ and let $H=\SL_2(\R)\times \{I\}<\SL_n(\R)$ be the subgroup acting on $u,v_1$ and fixing the other coordinates. For a generic matrix $M=\left(\begin{smallmatrix}a&b\\c&d\end{smallmatrix}\right)\in \SL_2(\R)$, we shall consider the lattice
\[
 \Lambda_M=(M\times I)\Lambda
 =\{(a u+b v_1,c u+d v_1,v_2,\ldots,v_k):
 u\in\Z,\ v\in L_K\}.
\]

We first show boundedness.
\begin{lem}\label{lem:sl-bounded}
Let $M$ be generic. Then the orbit $T\Lambda_M$ is bounded.
\end{lem}
The proof is similar to that of Lemma~\ref{lem:bounded} and is omitted.

To see that $T\Lambda_M$ is inhomogeneous, we note that for
$h=\diag(1,a_1,\ldots,a_k)\in T$, we have
\[
 h\Lambda_M=h(M\times I)h^{-1}\cdot h\Lambda
 =(M_{a_1}\times I)\cdot h\Lambda,\qquad\text{where }\;
 M_s=\begin{pmatrix}a&\frac1sb\\sc&d\end{pmatrix} \text{ for }s>0.
\]
We use the following two observations.

\begin{lem}\label{lem:three}
Let $F\le\SL_n(\R)$ be a closed subgroup. If a right coset $Ff$ contains $M_s$ for all $s$ in a nonempty open interval $I\subset(0,\infty)$, then $H\subseteq F$.
\end{lem}
\begin{proof}
We identify $M_s$ with $M_s\times I_{n-2}\in H$.
For $s,t\in I$ we have $M_tM_s^{-1}\in F$. Differentiating in $t$ at $t=s$ gives
\[
 M'_s M_s^{-1}= \begin{pmatrix}\frac1sbc&-\frac{1}{s^2}ab\\ cd&-\frac 1s bc\end{pmatrix}\in\Lie(F).
\]
These matrices span $\Lie(H)$ for $s\in I$ since $M$ is generic. This give $H\subseteq F$.
\end{proof}

\begin{prop}\label{prop:shear}
Let $F<\SL_n(\R)$ be a proper closed subgroup containing $H$, then $F\Lambda$ is not closed.
\end{prop}

\begin{proof}
Let $G=\SL_n(\R)$ and $V=\operatorname{span}_{\Q}\Lambda$.
The group $H\simeq\SL_2(\R)$ is generated by its upper and lower
unipotent subgroups. By Ratner's orbit closure theorem~\cite{Rat}
and its arithmetic refinement due to Shah~\cite{Shah91} and
Tomanov~\cite{Tom00} (see also~\cite[Theorems~2.3 and~2.4]{RSW}),
\[
 \overline{H\Lambda}=\mathbf L(\R)^\circ\Lambda,
\]
where $\mathbf L$ is the smallest algebraic $\Q$-subgroup of
$\SL(V)$ whose real points contain $H$.

Identify $V$ with $\Q\oplus K$ via
$(u,\alpha)\mapsto
 (u,c\sigma_1(\alpha),\ldots,c\sigma_k(\alpha)).$
Over the normal closure $E\subset\R$ of $K$, we have
\[
 V\otimes_{\Q}E=Ee_0\oplus\bigoplus_{i=1}^k Ee_i,
\]
where $e_0$ corresponds to $\Q$ and $e_i$ to $\sigma_i$.
In this basis $H$ is the standard copy of $\SL_2(\R)$ acting
on the first two coordinates, as $\diag(1,cI_k)$ normalizes $H$.
In particular,
\[
 I+tE_{01},\ I+tE_{10}\in\mathbf L(E)
 \qquad(t\in E).
\]
The Galois group $\operatorname{Gal}(E/\Q)$ preserves $\mathbf L(E)$,
fixes $e_0$ and permutes $e_1,\ldots,e_k$ transitively.
Taking Galois conjugates, we obtain
\[
 I+tE_{0i},\ I+tE_{i0}\in\mathbf L(E)
 \qquad(t\in E,\ 1\le i\le k).
\]
These elementary matrices generate $\SL_n(E)$, which is dense
in $\SL_n(\R)$. Hence $\mathbf L(\R)=G$ and
$\overline{H\Lambda}=G\Lambda$.

The closed orbit $F\Lambda$ contains $\overline{H\Lambda}$,
whence $G=F\operatorname{Stab}_G(\Lambda)$ is a countable union
of closed right cosets of $F$. By Baire's theorem, $F$ is open
and therefore equals $G$ by connectedness.
\end{proof}

\begin{proof}[Proof of Theorem~\ref{thm:sl}]
Fix a totally real field $K$ of degree $n-1$. 

Take $T=T_r={1}\times A_{n-1}$ and $x=\Lambda_M$ with $M$ generic. Then the orbit $Tx$ is bounded by Lemma~\ref{lem:sl-bounded}.

By Dirichlet's unit theorem, there exist $n-2$ many totally positive units $\varepsilon_1,\ldots,\varepsilon_{n-2}\in \mathcal O_K$ such that the logarithms of $h_i=\diag(1,\sigma_1(\varepsilon_i),\ldots,\sigma_k(\varepsilon_i))$
form a basis of $\Lie(T)$. Take $T_r$ to be the connected subgroup of $T$ whose Lie algebra is spanned by $\log h_1,\ldots,\log h_r$. Then we have $T_2\subseteq\cdots\subseteq T_{n-2}=T$ and $\dim T_r=r$.

Suppose that for some $2\le r\le n-2$ the set $\overline{T_rx}\setminus T_rx$ is covered by countably many closed orbits $F_jx_j$. Let $s_i=\sigma_1(\varepsilon_i)$ for $i=1,2$.
Since the units are multiplicatively independent and $\sigma_1$ is injective, $\log s_1/\log s_2$ is irrational. Therefore, using the fact that $h_1,h_2$ both fix $\Lambda$, we have
\[
 \overline{\{h_1^p h_2^q x: p,q\in \Z\}}=\overline{\{M_{s_1^p s_2^q}\Lambda: p,q\in \Z\}}=\overline{\{M_s\Lambda:s>0\}}\subseteq\overline{T_2x}\
 \subseteq T_rx\cup(\cup_{j=1}^\infty F_jx_j).
\]
Lifting to $\SL_n(\R)$ gives a cover of $\{M_s:s>0\}$ by countably many closed right cosets of $T_r$ or $F_j$. By Baire's theorem on $(0,\infty)$, one such coset $Ff$ contains $M_s$ for all $s\in I$, where $I$ is a nonempty open interval. 

By Lemma~\ref{lem:three}, this shows $H\subseteq F$, which implies $F\neq T_r$. Therefore, $Ff\Lambda=F_jx_j$ for some $j$ and $F_jx_j=F_jM_s\Lambda=F_j\Lambda$. This shows that $F_j\Lambda$ is closed, which contradicts Proposition~\ref{prop:shear}. Therefore, $T_rx$ is countably inhomogeneous.
\end{proof}

\begin{remark}\leavevmode
\begin{enumerate}
\setlength{\itemsep}{3pt}
\setlength{\parskip}{0pt}
\item[\textup{(i)}] Proposition~\ref{prop:shear} also holds if we replace closedness of $F\Lambda$
by the assumption that $\Lie(F)$ is defined over $\Q$ in a lattice
basis of $\Lambda$.

\item[\textup{(ii)}] Theorem~\ref{thm:sl} also follows from a construction similar to that of Theorem~\ref{thm:sp}. Take
\[
 T_{n-2}=A_2\times A_{n-2},\qquad x=M(L\oplus L_K),
\]
where $L$ is given by Proposition~\ref{prop:directions}, $K$ is a totally real field of degree $k=n-2$ and $M$ acts as a generic matrix on $u_2,v_1$ in coordinates $(u_1,u_2,v_1,\ldots,v_k)$. The proof is more similar to that of Theorem~\ref{thm:sp}.

\item[\textup{(iii)}] In both constructions the orbits $T_rx$ are not countably
strongly inhomogeneous. In fact,
\[
 \overline{T_rx}\subseteq Dx\cup P_U\Z^n\cup P_V\Z^n,
\]
where  $P_U$ is the stabilizer of the subspace $U$ spanned by the $u$-coordinates, $P_V$ is the stabilizer of the subspace $V$ spanned by the $v$-coordinates, and $D$ is the common stabilizer of
$U\oplus V_1,V_2,\ldots,V_k$, where $V_i$ is the $v_i$-axis.
\end{enumerate}
\end{remark}

\end{document}